\documentclass[11pt,a4paper]{article}
\usepackage[T1]{fontenc}
\usepackage{lmodern}
\usepackage{amsmath,amssymb,amsthm}
\usepackage[left=27mm,right=27mm,top=28mm,bottom=29mm]{geometry}
\usepackage{microtype}
\usepackage{indentfirst}
\usepackage{xcolor}
\usepackage{hyperref}
\hypersetup{
  colorlinks=true,linkcolor=red,citecolor=blue,urlcolor=blue,
  pdftitle={A proof of Erd\H{o}s's conjecture on the longest cycle in a sparse random graph},
  pdfauthor={Hanzhi Bai and Xiaohan Wu},
  pdfkeywords={random graphs, longest cycle, longest path, matchings}
}
\numberwithin{equation}{section}

\newtheoremstyle{numbered}
  {7pt plus 2pt minus 2pt}{7pt plus 2pt minus 2pt}
  {\itshape}{}{\bfseries}{.}{.5em}
  {\thmname{#1}\thmnumber{ \textcolor{red}{#2}}\thmnote{ (#3)}}
\theoremstyle{numbered}
\newtheorem{theorem}{Theorem}[section]
\newtheorem{conjecture}[theorem]{Conjecture}
\newtheorem{corollary}[theorem]{Corollary}
\newtheorem{proposition}[theorem]{Proposition}
\newtheorem{lemma}[theorem]{Lemma}

\newcommand{\E}{\mathbb{E}}
\newcommand{\Prob}{\mathbb{P}}
\newcommand{\Var}{\operatorname{Var}}
\newcommand{\Poi}{\operatorname{Poisson}}
\newcommand{\eps}{\varepsilon}
\newcommand{\law}{\mathrel{\overset{\mathrm d}{=}}}
\newcommand{\distto}{\xrightarrow{\mathrm d}}
\newcommand{\probto}{\xrightarrow{\mathbb P}}
\newcommand{\Gbin}[1]{G_n(#1)}
\newcommand{\Gun}[1]{\widehat G_n(#1)}
\newcommand{\ball}[3]{B_{#1}(#2,#3)}
\newcommand{\newcite}[1]{{\hypersetup{citecolor=blue}\cite{#1}}}

\title{On Erdős’s conjecture on longest cycles in random graphs}
\author{Hanzhi Bai\thanks{School of Mathematics, Shandong University, Jinan, China. \texttt{bhz@mail.sdu.edu.cn}. Supported by the Scientific and Technological Research Program of Chongqing Municipal Education Commission (Grant No.~KJZD-K202502601).}
\and Xiaohan Wu\thanks{School of Mathematical Sciences, Nankai University. \texttt{xiaohanwu@mail.nankai.edu.cn}.}
\and Jin Yan\thanks{School of Mathematics, Shandong University, Jinan, China. \texttt{yanj@sdu.edu.cn}. Supported by the National Natural Science Foundation of China (Grant No.~12571373).}}
\date{}

\begin{document}
\maketitle

\begin{abstract}
In 1975, Erd\H{o}s conjectured that, for every fixed~$C>1/2$, the length of a longest cycle in the uniform random graph~$G(n,\lfloor Cn\rfloor)$ is asymptotic to~$f(C)n$ with probability tending to one, where~$f(C)\to1$ as~$C\to\infty$. He also suggested that~$f$ is continuous and strictly increasing on~$[1/2,\infty)$.

We found the following result with assistance of ChatGPT, which settles the conjecture and confirms both suggestions. For every fixed~$c\ge0$, the circumference (zero for an acyclic graph) and the order of a longest path, divided by~$n$, converge almost surely to the same deterministic limit~$\phi(c)$ in both~$G(n,c/n)$ and~$G(n,\lfloor cn/2\rfloor)$. The function~$\phi$ is continuous, vanishes on~$[0,1]$, is strictly increasing and locally bi-Lipschitz on~$(1,\infty)$, and tends to one at infinity. Thus~$f(C)=\phi(2C)$.
\end{abstract}

\section{Introduction}

The \emph{circumference}~$L(G)$ of a graph~$G$ is the maximum length of a cycle in~$G$, with~$L(G)=0$ if~$G$ has no cycle. Let~$P(G)$ be the maximum order of a path in~$G$. We consider two random graphs on~$[n]=\{1,\ldots,n\}$. In~$G(n,p)$ each possible edge occurs independently with probability~$p$, whereas~$G(n,m)$ is chosen uniformly from all graphs with exactly~$m$ edges. We say that an event holds with high probability if its probability tends to one as~$n\to\infty$.

The uniform model was introduced by Erd\H{o}s and R\'enyi~\newcite{ER1959} in~1959, and the binomial model by Gilbert~\newcite{Gilbert} in the same year. A fundamental result of Erd\H{o}s and R\'enyi~\newcite{ER1960} is that the structure of~$G(n,m)$ changes around~$m=n/2$. If~$0<C<1/2$ is fixed, then every component of~$G(n,\lfloor Cn\rfloor)$ has order~$O(\log n)$ with high probability. If~$C>1/2$ is fixed, then with high probability there is a unique component of order~$(\rho_C+o(1))n$, where~$\rho_C$ is the positive solution of~$1-\rho_C=e^{-2C\rho_C}$, and all other components have order~$O(\log n)$. The existence of this large component raises the question of how many of its vertices can lie on a single cycle.

The study of long cycles is also closely related to that of Hamilton cycles. Koml\'os and Szemer\'edi~\newcite{KomlosSzemeredi} established the threshold for the existence of a Hamilton cycle in~$G(n,m)$ at~$m=\tfrac12n(\log n+\log\log n)$. The range~$m=\lfloor Cn\rfloor$ for fixed~$C$ lies far below this threshold. Moreover, every cycle is contained in the \emph{$2$-core}, the subgraph obtained by repeatedly deleting vertices of degree at most one until none remain. Ding, Lubetzky and Peres~\newcite{DLP} gave a detailed description of the structure of the largest component, including its~$2$-core, in~$G(n,c/n)$ for fixed~$c>1$. The order of the~$2$-core provides an upper bound on the circumference, and determining the length of a longest cycle requires understanding how much of that subgraph can be covered by one cycle. It is therefore natural to ask how the asymptotic proportion of vertices on a longest cycle depends on the number of edges.

\begin{samepage}
In~1975, Erd\H{o}s~\cite[Section~VII, p.~188]{Erdos} proposed the following conjecture, stated here for the range in which the limiting proportion is positive.

\begin{conjecture}\label{conj:erdos}
There is a function~$f\colon(1/2,\infty)\to(0,1)$ with~$\lim_{C\to\infty}f(C)=1$ such that, for every fixed~$C>1/2$, with high probability
\begin{equation*}
 L\bigl(G(n,\lfloor Cn\rfloor)\bigr)=(1+o(1))f(C)n\,.
\end{equation*}
\end{conjecture}
\end{samepage}

In the same paragraph, Erd\H{o}s noted that the limiting proportion at~$C=1/2$ is zero and suggested that, on setting~$f(1/2)=0$, the function~$f$ might be continuous and strictly increasing on~$[1/2,\infty)$. At the endpoint the assertion thus takes the form~$L(G(n,\lfloor n/2\rfloor))/n\probto0$.

It is convenient to use the asymptotic average degree~$c=2C$ as our parameter. Write~$\Gbin{c}=G(n,c/n)$ and~$\Gun{c}=G(n,\lfloor cn/2\rfloor)$. Ajtai, Koml\'os and Szemer\'edi~\cite{AKS} proved that for every fixed~$c>1$, with high probability~$\Gbin{c}$ contains a path of order at least~$\alpha(c)n$ for some~$\alpha(c)>0$. A linear lower bound for the circumference follows by taking such a path at a smaller parameter~$c'\in(1,c)$ and adding independent edges. More precisely, choose the path in~$\Gbin{c'}$ and then add each possible edge independently with probability~$(c-c')/(n-c')$. The union has the law of~$\Gbin{c}$. The first and last thirds of the path give~$\Omega(n^2)$ pairs, so the conditional probability that none receives an edge in the second round is~$e^{-\Omega(n)}$. An edge between these two thirds closes a cycle containing the middle third. Krivelevich and Sudakov~\cite{KS} later gave a short proof of the linear lower bound by depth-first search.

More precise estimates are known both for large~$c$ and for~$c$ close to one. For large~$c$, Frieze~\cite[Theorem~1.2]{Frieze} showed that the supremum of the constants~$\alpha$ for which~$L(\Gbin{c})\ge\alpha n$ with high probability is~$1-(1+o(1))ce^{-c}$ as~$c\to\infty$. Near the critical point, \L uczak~\cite{Luczak} proved that if~$m=n/2+s$ with~$s=o(n)$ and~$s^3/n^2\to\infty$, then with high probability the circumference of~$G(n,m)$ has order~$s^2/n$. Kemkes and Wormald~\cite{KW} improved the upper bound in this range. Anastos~\cite{AnastosLower} improved the lower bound in the corresponding binomial model. The parameter in these near-critical estimates tends to one when expressed as an average degree. Conjecture~\ref{conj:erdos} concerns a fixed average degree greater than one in the limit.

Anastos and Frieze~\cite{AF} proved that~$L(\Gbin{c})/n$ converges almost surely to a deterministic limit for all sufficiently large fixed~$c$. They also obtained the same asymptotic proportion for a longest path. Anastos~\cite{Anastos} extended the result to~$c\ge20$ and proved continuity of the limiting function in that range. More recently, Anastos, Erde, Kang and Pfenninger~\cite[Theorem~1.2]{AEKP} proved a central limit theorem for the circumference for every fixed~$c\ge20$. The existence of the limiting proportion for~$1<c<20$ lies outside the range of those results.

We establish the limit throughout the supercritical range. We also give a quantitative form of the continuity and strict increase suggested by Erd\H{o}s.

\begin{theorem}\label{thm:main}
There is a continuous function~$\phi\colon[0,\infty)\to[0,1)$ such that~$\phi(c)=0$ for~$0\le c\le1$ and~$\lim_{c\to\infty}\phi(c)=1$. For each fixed~$c\ge0$, if~$G$ has either the distribution of~$\Gbin{c}$ or that of~$\Gun{c}$, then
\begin{equation*}
 \left(\frac{L(G)}{n},\frac{P(G)}{n}\right)\probto\bigl(\phi(c),\phi(c)\bigr)\,.
\end{equation*}
For each fixed~$c$, this convergence holds almost surely under any coupling of the graphs for different~$n$. Furthermore, for every compact interval~$I\subset(1,\infty)$ there are constants~$0<d_I\le D_I<\infty$ such that for all~$a,b\in I$ with~$a\le b$,
\begin{equation}\label{eq:main}
 d_I(b-a)\le\phi(b)-\phi(a)\le D_I(b-a)\,.
\end{equation}
\end{theorem}

The lower bound in~\eqref{eq:main} implies that~$\phi$ is strictly increasing on~$(1,\infty)$. In particular, for~$c>1$, choosing~$1<a<c$ gives~$\phi(c)>\phi(a)\ge0$. Thus~$\phi$ is strictly increasing on~$[1,\infty)$, and~\eqref{eq:main} says that it is locally bi-Lipschitz on~$(1,\infty)$.

\begin{corollary}\label{cor:erdos}
Conjecture~\ref{conj:erdos} holds with~$f(C)=\phi(2C)$. This function extends continuously to~$C=1/2$ by setting~$f(1/2)=0$, is strictly increasing on~$[1/2,\infty)$ and is locally bi-Lipschitz on~$(1/2,\infty)$.
\end{corollary}

\begin{proof}
Taking~$c=2C$ in the uniform model gives exactly~$\lfloor Cn\rfloor$ edges. For~$C>1/2$, division by the positive number~$\phi(2C)$ gives the relative asymptotic in Conjecture~\ref{conj:erdos}. The remaining assertions follow from Theorem~\ref{thm:main} under the same change of variable.
\end{proof}

\paragraph{Proof idea.}
Adding one edge to a path can turn it into a cycle through all its vertices. To control the effect of a single edge, we first maximise the number of vertices covered by disjoint cycles and non-trivial paths, deducting a fixed amount~$2K$ for each path. This maximum bounds the circumference from above. The deduction ensures that short paths may be omitted from a maximising family. Once the remaining paths and cycles have been divided into long subpaths, independent extra edges can be used to join most of them into a single cycle.

There is a difficulty in this last step. To reserve the extra edges we must choose the family at some~$c'<c$, whereas the upper bound comes from the maximum at~$c$. The direct upper bound on the difference of the two limiting proportions is proportional to~$K(c-c')$. To let~$K$ grow, we need a bound independent of~$K$.

We obtain this bound by representing the maximum as a weighted matching problem on an auxiliary graph. Bordenave, Lelarge and Salez~\cite{BLS} used a recursion for the probability that a vertex is unmatched to study matchings on sequences of graphs with convergent rooted neighbourhoods. Salez~\cite{Salez} obtained limiting formulae for the largest number of edges in a subgraph of bounded maximum degree when the limiting rooted graph is a tree. In our problem a path and a cycle of the same order have different contributions, with a difference that grows with~$K$. The matching representation allows us to express the change in the limiting maximum through two independent random trees. A bound on the positive tail of the resulting random variable gives the required upper estimate uniformly in~$K$. A lower bound on the probability that the same variable exceeds a fixed positive value gives the other inequality in~\eqref{eq:main}.

\paragraph{Organization of the paper.}
Section~\ref{sec:prelim} introduces the maximum and states the two estimates we need. Sections~\ref{sec:matching} and~\ref{sec:fixed} give the matching representation and establish the limit for fixed~$K$. Section~\ref{sec:tree} proves the bounds independent of~$K$. In Section~\ref{sec:joining} we construct a single cycle and prove convergence for~$\Gbin{c}$ when~$c>1$. Section~\ref{sec:finish} completes the proof of Theorem~\ref{thm:main}.

\section{Preliminaries}\label{sec:prelim}

\subsection{Notation}

We use the graph terminology of Diestel~\cite{Diestel}. All graphs are finite and simple unless we explicitly consider an infinite tree or a digraph. We write~$e(G)=|E(G)|$ and denote the set of neighbours of~$v$ by~$N_G(v)$. Put~$d_G(v)=|N_G(v)|$ and~$\Delta(G)=\max_{v\in V(G)}d_G(v)$. The graph~$G-x$ is obtained by deleting the vertex~$x$ and all edges incident with it. For distinct non-adjacent vertices~$u,v$, we write~$G+uv$ for the graph obtained by adding the edge~$uv$. The order of a path is its number of vertices, one more than its length. In particular, a path of order one is trivial. Deleting an edge from a cycle gives a path of the same order, so~$L(G)\le P(G)$.

For a vertex~$x$ of a graph~$G$ and an integer~$r\ge0$, the ball of radius~$r$ about~$x$ consists of the vertices at distance at most~$r$ from~$x$. Write~$\ball rGx$ for the subgraph induced by this set, rooted at~$x$. When comparing such rooted graphs we ignore vertex labels and retain any edge weights. In a rooted tree the vertices at distance~$r$ from the root form its~$r$th level. The neighbours of a vertex in the next level are its successors. Let~$T_c$ be the random rooted tree obtained by starting with a root~$o$ and giving each vertex, independently, a Poisson number of successors with mean~$c$.

All logarithms are natural. We write~$x_+=\max\{x,0\}$ and~$(n)_j=n(n-1)\cdots(n-j+1)$. We denote the Poisson distribution of mean~$c$ by~$\Poi(c)$ and the binomial distribution with parameters~$m,p$ by~$\operatorname{Bin}(m,p)$. The symbols~$\law$, $\distto$ and~$\probto$ denote equality in distribution, convergence in distribution and convergence in probability, respectively. We consider~$n$ large enough that the random graphs in question are defined. To prove almost sure convergence under any coupling of the graphs for different~$n$, we shall show that the probabilities of deviations by any fixed positive amount are summable in~$n$.

\subsection{A maximum over paths and cycles}

Let~$K\ge2$ be an integer. Set~$g_K(0)=0$, $g_K(1)=1-K$ and~$g_K(2)=1$. We consider the maximum
\begin{equation}\label{eq:FK}
 F_K(G)=\max_{\substack{H\subseteq G,\ V(H)=V(G)\\ \Delta(H)\le2}}
 \sum_{v\in V(G)}g_K(d_H(v))\,.
\end{equation}
Every component of~$H$ is an isolated vertex, a non-trivial path or a cycle. A cycle contributes its order. A non-trivial path of order~$s$ has two ends and~$s-2$ inner vertices, so it contributes~$2(1-K)+s-2=s-2K$. Thus the sum in~\eqref{eq:FK} counts the non-isolated vertices of~$H$ and deducts~$2K$ for each non-trivial path component.

The edgeless spanning subgraph gives value zero, and no vertex contributes more than one. Taking a longest cycle or a longest path together with the remaining vertices as isolated vertices gives
\begin{equation}\label{eq:comparison}
 \max\{L(G),P(G)-2K\}\le F_K(G)\le |V(G)|\,.
\end{equation}
The bound on~$P(G)$ also holds if~$G$ has no edge. The value~$F_K(G)$ is non-increasing in~$K$. Moreover, a maximising subgraph can be chosen so that every non-trivial path component has order at least~$2K+1$. Indeed, deleting all edges of any shorter path component does not decrease the sum.

Adding an edge cannot decrease~$F_K$. Conversely, take a maximising subgraph of~$G+uv$. If it contains~$uv$, delete this edge. At either end the degree changes from two to one or from one to zero, so the loss at that end is at most~$K$. If it does not contain~$uv$, it is already a subgraph of~$G$. Hence
\begin{equation}\label{eq:one-edge}
 0\le F_K(G+uv)-F_K(G)\le 2K\,.
\end{equation}

We shall prove two results about~$F_K$. The first gives a deterministic limit when the penalty is fixed.

\begin{proposition}\label{prop:fixed}
For every integer~$K\ge2$ and every~$c\ge0$, the limit
\begin{equation*}
 \phi_K(c)=\lim_{n\to\infty}\frac{1}{n}\E F_K(\Gbin{c})
\end{equation*}
exists. For each~$\eps>0$ there is a constant~$\gamma>0$, depending only on~$K,c,\eps$, such that, for all sufficiently large~$n$,
\begin{equation*}
 \Prob\bigl(\lvert F_K(\Gbin{c})-n\phi_K(c)\rvert>\eps n\bigr)\le 2e^{-\gamma n}\,.
\end{equation*}
\end{proposition}

The second result controls the change in~$\phi_K$ as the edge probability increases. Coupling the graphs at~$a/n$ and~$b/n$ by using the same independent uniform random variables for all potential edges, we see from~\eqref{eq:one-edge} that~$\phi_K(b)-\phi_K(a)\le K(b-a)$ for~$0\le a\le b$. Indeed, the expected number of additional edges is~$(b-a)(n-1)/2$, and each increases the maximum by at most~$2K$. This bound grows with~$K$. We shall need an upper bound independent of~$K$ and a positive lower bound of the same order.

\begin{proposition}\label{prop:regular}
For every compact interval~$I\subset(1,\infty)$ there are constants~$0<d_I\le D_I<\infty$ such that, for every integer~$K\ge2$ and all~$a,b\in I$ with~$a\le b$,
\begin{equation}\label{eq:uniform}
 d_I(b-a)\le\phi_K(b)-\phi_K(a)\le D_I(b-a)\,.
\end{equation}
\end{proposition}

By monotonicity in~$K$ and the bounds in~\eqref{eq:comparison}, Proposition~\ref{prop:fixed} allows us to define
\begin{equation}\label{eq:phi}
 \phi(c)=\lim_{K\to\infty}\phi_K(c)=\inf_{K\ge2}\phi_K(c)\,.
\end{equation}
This is a non-decreasing function of~$c$. Taking the limit at the two fixed points~$a$ and~$b$ in~\eqref{eq:uniform} gives the same inequalities for~$\phi$. In particular, $\phi$ is continuous on~$(1,\infty)$, and~$\phi(c)>0$ for~$c>1$ by applying the lower bound on any interval~$[a,c]$ with~$1<a<c$. The remaining task will be to identify~$\phi$ with the limiting proportion of vertices in a longest cycle.

\subsection{Concentration}

We give the estimate used both for~$F_K$ and for the number of edges. The factor~$c/n$ in the conditional variances is essential when revealing the~$\binom n2$ potential edges.

\begin{lemma}\label{lem:concentration}
Fix~$c\ge0$ and~$B>0$. Suppose that a real-valued function~$Y$ of a graph on~$[n]$ changes by at most~$B$ when one edge is added or deleted. For every~$\eps>0$ there is a constant~$\gamma=\gamma(c,B,\eps)>0$ such that, with~$G=\Gbin{c}$,
\begin{equation*}
 \Prob\bigl(\lvert Y(G)-\E Y(G)\rvert>\eps n\bigr)\le 2e^{-\gamma n}\,.
\end{equation*}
\end{lemma}

\begin{proof}
List the possible edges in a fixed order and write~$\xi_1,\ldots,\xi_m$ for their indicators, where~$m=\binom n2$. Put~$p=c/n$ and let~$\mathcal F_i$ be the information given by the first~$i$ indicators. Write~$Y=Y(G)$ and~$D_i=\E(Y\mid\mathcal F_i)-\E(Y\mid\mathcal F_{i-1})$. Given the first~$i-1$ indicators, let~$y_0$ and~$y_1$ be the expectations obtained by setting~$\xi_i$ to zero and to one, respectively, and averaging over the remaining indicators. Using the same remaining indicators in both graphs gives~$|y_1-y_0|\le B$. Since~$\xi_i$ is independent of~$\mathcal F_{i-1}$, we have~$D_i=(\xi_i-p)(y_1-y_0)$. In particular, $|D_i|\le B$ and
\begin{equation*}
 \E(D_i^2\mid\mathcal F_{i-1})=p(1-p)(y_1-y_0)^2\le pB^2\,.
\end{equation*}

For~$i<j$, the variable~$D_i$ is~$\mathcal F_{j-1}$-measurable and~$\E(D_j\mid\mathcal F_{j-1})=0$, so~$\E(D_iD_j)=0$. Hence~$\Var Y=\sum_i\E D_i^2\le mpB^2$. In particular, taking~$Y=F_K$ gives~$\Var F_K(\Gbin{c})\le2cK^2(n-1)$ by~\eqref{eq:one-edge}.

For~$|t|\le 1/B$, the inequality~$e^x\le1+x+x^2$ for~$|x|\le1$ and the zero conditional mean of~$D_i$ give
\begin{equation*}
 \E(e^{tD_i}\mid\mathcal F_{i-1})\le 1+t^2pB^2\le\exp(t^2pB^2)\,.
\end{equation*}
Successive conditioning, starting with~$D_m$, now yields
\begin{equation*}
 \E\exp\bigl(t(Y-\E Y)\bigr)\le\exp(mt^2pB^2)\le\exp(ct^2B^2n/2)\,.
\end{equation*}
Choose~$t>0$ with~$tB\le1$ and~$ctB^2\le\eps$. Applying Markov's inequality with~$t$ and~$-t$ bounds each tail by~$\exp(-t\eps n/2)$.
\end{proof}

\section{Matchings in an auxiliary graph}\label{sec:matching}

A maximising subgraph in~\eqref{eq:FK} may change substantially when a single edge is added. We first replace the maximum by the logarithm of a sum over matchings. The change in this logarithm can be computed from the probabilities that certain vertices are unmatched.

\subsection{The weighted sum}

Let~$J$ be a finite graph with a positive weight~$w_e$ on each edge~$e$. For a matching~$Q$ in~$J$, put~$w(Q)=\prod_{e\in Q}w_e$, with~$w(\varnothing)=1$. Define
\begin{equation*}
 Z(J)=\sum_{Q}w(Q)\,,
\end{equation*}
where the sum is over all matchings of~$J$. We give~$Q$ probability~$w(Q)/Z(J)$, and write~$\Prob_J$ and~$\E_J$ for probability and expectation under this distribution. If~$J$ is itself random, these refer to the distribution conditional on~$J$.

Fix an integer~$K\ge2$, a real number~$M>K+2$ and a real parameter~$\beta\ge1$. For a graph~$G$, construct a weighted graph~$J(G)$ as follows. For each~$v\in V(G)$ take two vertices~$v_1,v_2$ and join them by an edge of weight~$e^{\beta(2K-1)}$. For each edge~$e=uv\in E(G)$ take two further vertices~$u_e,v_e$ and join them by an edge of weight~$e^{2\beta M}$. Join~$u_e$ to both~$u_1,u_2$ and~$v_e$ to both~$v_1,v_2$, giving each of these four edges weight~$e^{\beta(M+K)}$. These are all the vertices and edges of~$J(G)$.

The logarithm of the weight of the matching consisting of all edges~$v_1v_2$ and~$u_ev_e$ is~$\beta((2K-1)|V(G)|+2Me(G))$. We subtract its contribution on the logarithmic scale and set
\begin{equation}\label{eq:smoothed}
 F_{K,\beta}(G)=\frac{1}{\beta}\log Z(J(G))-2Me(G)-(2K-1)|V(G)|\,.
\end{equation}
We keep~$M$ fixed for each~$K$ and suppress it from the notation.

\begin{lemma}\label{lem:approx}
For every finite graph~$G$,
\begin{equation}\label{eq:approx}
 0\le F_{K,\beta}(G)-F_K(G)\le\frac{\log 2}{\beta}\bigl(|V(G)|+5e(G)\bigr)\,.
\end{equation}
\end{lemma}

\begin{proof}
First consider a matching~$Q$ of maximum weight in~$J(G)$. For an edge~$e=uv$ of~$G$, suppose that~$u_e$ is matched to one of~$u_1,u_2$ but~$v_e$ is matched to neither~$v_1$ nor~$v_2$. Then~$v_e$ is unmatched. We can replace the edge at~$u_e$ by~$u_ev_e$, increasing the weight by a factor~$e^{\beta(M-K)}>1$. The same argument applies with~$u$ and~$v$ interchanged. If neither vertex is matched to a vertex of the corresponding pair, the edge~$u_ev_e$ must be in~$Q$, since otherwise we could add it. Likewise, $v_1v_2$ belongs to~$Q$ whenever neither~$v_1$ nor~$v_2$ is matched to any~$v_e$.

Let~$H$ be the spanning subgraph of~$G$ consisting of the edges~$e=uv$ for which~$u_e$ and~$v_e$ are both matched to vertices of their respective pairs. Since the edges of~$Q$ have disjoint ends, at most two such edges are incident with any vertex of~$G$. Conversely, given any spanning subgraph~$H$ with~$\Delta(H)\le2$, assign the edges of~$H$ at each~$v$ injectively to~$v_1,v_2$. Match each~$v_e$ with the vertex assigned to~$e$ when~$e\in E(H)$. For every~$e=uv\notin E(H)$ use~$u_ev_e$, and for every isolated vertex~$v$ of~$H$ use~$v_1v_2$. This constructs a matching with the required choices.

For each edge of~$H$, two edges of weight~$e^{\beta(M+K)}$ replace one of weight~$e^{2\beta M}$. The gain in~$\beta^{-1}\log w(Q)$ is~$2K$, of which we assign~$K$ to each end. At every non-isolated vertex of~$H$ we also lose~$2K-1$ by omitting~$v_1v_2$. The net contribution of a vertex of positive degree~$j$ is therefore~$Kj-(2K-1)=g_K(j)$. An isolated vertex contributes zero. The two constructions give
\begin{equation*}
 \frac{1}{\beta}\log\max_Q w(Q)=2Me(G)+(2K-1)|V(G)|+F_K(G)\,.
\end{equation*}
The sum~$Z(J(G))$ is at least its largest term and at most that term times the number of matchings. Since~$J(G)$ has~$|V(G)|+5e(G)$ edges, it has at most~$2^{|V(G)|+5e(G)}$ edge sets. Taking logarithms proves~\eqref{eq:approx}.
\end{proof}

\subsection{Adding one edge}

For a matching of~$J=J(G)$ chosen with the probabilities above, let~$Y_v$ be the number of unmatched vertices in~$\{v_1,v_2\}$. We write~$U_v=\E_JY_v$ and~$U_{uv}=\E_J(Y_uY_v)$. Set~$A=1+e^{2\beta M}$ and~$D=e^{\beta(M+K)}$.

\begin{lemma}\label{lem:ratio}
For distinct non-adjacent vertices~$u,v$ of~$G$,
\begin{equation}\label{eq:ratio}
 \frac{Z(J(G+uv))}{Z(J(G))}=A+D(U_u+U_v)+D^2U_{uv}\,.
\end{equation}
The increment~$\Delta_{uv}F_{K,\beta}(G)=F_{K,\beta}(G+uv)-F_{K,\beta}(G)$ lies in~$[0,2K+\beta^{-1}\log 10]$ and satisfies
\begin{equation}\label{eq:delta}
 \Delta_{uv}F_{K,\beta}(G)
 =\frac{1}{\beta}\log\!\left(\frac{A+D(U_u+U_v)+D^2U_{uv}}{e^{2\beta M}}\right).
\end{equation}
\end{lemma}

\begin{proof}
Write~$e=uv$. Fix a matching~$Q$ in~$J(G)$ and sum the weights of all matchings in~$J(G+uv)$ whose restriction to~$J(G)$ is~$Q$. Divide this sum by~$w(Q)$. If neither new vertex is matched to an old vertex, we may use~$u_ev_e$ or leave both new vertices unmatched, giving~$A$. If only~$u_e$ is matched to an old vertex, it has~$Y_u$ choices, each of weight~$D$. The corresponding contribution for~$v_e$ is~$DY_v$. Finally, if both new vertices are matched to old vertices, the two choices are from disjoint sets and give~$D^2Y_uY_v$. Averaging over~$Q$ gives~\eqref{eq:ratio}, and~\eqref{eq:smoothed} gives~\eqref{eq:delta}.

The ratio inside the logarithm in~\eqref{eq:delta} is at least one. Since~$0\le Y_u,Y_v\le2$, it is at most
\begin{equation*}
 1+e^{-2\beta M}+4e^{\beta(K-M)}+4e^{2\beta K}\le 10e^{2\beta K}\,.
\end{equation*}
This proves the stated bounds.
\end{proof}

The product~$U_uU_v$ cannot in general replace~$U_{uv}$ in~\eqref{eq:ratio}. We next prove that the difference tends to zero in probability for two fixed vertices of the random graph with their mutual edge omitted.

\section{The limit for fixed \texorpdfstring{$K$}{K}}\label{sec:fixed}

We first keep~$K,M,\beta$ fixed. The probability that a vertex is unmatched can be approximated using only the graph near that vertex. We use this fact first to find the limiting law of~$U_v$, then to estimate the effect of deleting~$u_1$ or~$u_2$ on the probabilities at~$v_1,v_2$.

\subsection{Unmatched vertices}

For a finite weighted graph~$J$ and~$x\in V(J)$, let~$p_J(x)$ be the probability under~$\Prob_J$ that~$x$ is unmatched. The matchings leaving~$x$ unmatched are precisely the matchings of~$J-x$. Those using~$xy$ have total weight~$w_{xy}Z(J-x-y)$. It follows that~$p_J(x)=Z(J-x)/Z(J)$ and
\begin{equation}\label{eq:recursion-p}
 p_J(x)=\left(1+\sum_{y\in N_J(x)}w_{xy}p_{J-x}(y)\right)^{-1}.
\end{equation}
In particular, if~$d_J(x)\le d$ and the incident edge weights are at most~$W$, then~$(1+dW)^{-1}\le p_J(x)\le1$.

The following estimate uses only the degrees near the two roots. All degrees in its hypothesis are taken in the original graphs, including those of vertices at distance exactly~$R$ from a root.

\begin{lemma}\label{lem:local}
Let~$R\ge0$ and~$d\ge1$ be integers. Let~$(J,x)$ and~$(J',x')$ be finite rooted graphs with positive edge weights at most~$W$. Suppose that~$\ball RJx$ and~$\ball R{J'}{x'}$ are isomorphic as rooted weighted graphs, and that every vertex in either ball has degree at most~$d$ in its graph. Then
\begin{equation}\label{eq:local}
 \bigl|\log p_J(x)-\log p_{J'}(x')\bigr|
 \le\log(1+dW)\left(\frac{dW}{1+dW}\right)^R.
\end{equation}
\end{lemma}

\begin{proof}
For~$R=0$ the assertion follows from the bounds on~$p_J(x)$ and~$p_{J'}(x')$. For~$R\ge1$, use the given isomorphism to list the neighbours of the roots in corresponding order. Denote the common incident weights by~$w_1,\ldots,w_k$. On taking logarithms in~\eqref{eq:recursion-p}, the function of the logarithms of the~$k$ probabilities on the right is
\begin{equation*}
 H(t_1,\ldots,t_k)=-\log\!\left(1+\sum_{i=1}^kw_i e^{t_i}\right).
\end{equation*}
For~$t_i\le0$, the sum of the absolute values of its partial derivatives is
\begin{equation*}
 \sum_{i=1}^k\left|\frac{\partial H}{\partial t_i}\right|
 =\frac{\sum_iw_ie^{t_i}}{1+\sum_iw_ie^{t_i}}
 \le\frac{dW}{1+dW}\,.
\end{equation*}
Integrating along the line segment between two input vectors shows that the difference of the outputs is at most~$dW/(1+dW)$ times the largest coordinate difference.

If the roots have no neighbours, both probabilities equal one. Otherwise let~$y,y'$ be corresponding neighbours. Every path of length at most~$R-1$ from~$y$ in~$J-x$ lies in~$\ball RJx$, and the analogous statement holds in~$J'-x'$. The isomorphism therefore induces an isomorphism between~$\ball{R-1}{J-x}{y}$ and~$\ball{R-1}{J'-x'}{y'}$. Deletion does not increase any degree. Applying the induction hypothesis to each such pair and then the bound for~$H$ proves~\eqref{eq:local}.
\end{proof}

\subsection{Two prescribed vertices}

Fix~$c\ge0$ and distinct vertices~$u,v\in[n]$. Write~$G_n^-$ for the graph in which~$uv$ is absent and all other edges occur independently with probability~$c/n$. This definition allows us to add~$uv$ without conditioning on any of the other edges.

\begin{lemma}\label{lem:explore}
For any fixed integer~$R\ge0$ and fixed vertex~$x$, the rooted graph~$\ball R{\Gbin{c}}x$ converges in distribution to~$\ball R{T_c}o$. The two rooted graphs~$\ball R{G_n^-}u$ and~$\ball R{G_n^-}v$ are disjoint with probability tending to one and converge jointly in distribution to the corresponding rooted subgraphs of two independent copies of~$T_c$.
\end{lemma}

\begin{proof}
Start with one or both roots and explore the graph in order of increasing distance from the set of roots. At each step take the next reached but unexamined vertex at distance less than~$R$ and test all edges from it to vertices not yet reached. Retain the edge by which each new vertex is reached. Fix an integer~$b\ge2$. At the end of each step, after all these tests have been made, stop if the total number of reached vertices exceeds~$b$.

Suppose that~$j\le b$ vertices have been reached at the start of a step. Conditional on the preceding tests, the number of new neighbours at this step has distribution~$\operatorname{Bin}(n-j,c/n)$. Indeed, each pair tested is new, and in the two-root case the omitted edge~$uv$ has both ends in the initial set. For fixed~$b$ these distributions converge to~$\Poi(c)$ uniformly over~$j\le b$. At most~$b$ steps are taken. Multiplying the conditional probabilities for any prescribed sequence of counts before stopping gives in the limit the product of the corresponding Poisson probabilities. There are only finitely many sequences that complete the exploration without exceeding~$b$.

If the exploration is completed within this bound, test all remaining pairs among the reached vertices, including pairs in the last level. Conditional on the preceding tests, the probability of any additional edge is at most~$b^2c/n$. This includes edges between the two trees. If there is no additional edge, the induced subgraphs are exactly the trees just explored. In particular, in the two-root case they are disjoint. The product of the Poisson probabilities above is precisely the probability of the same counts when exploring one copy or two independent copies of~$T_c$ with the same stopping rule.

For each root the expected number of vertices reached through distance~$R$ is at most~$\sum_{i=0}^R c^i$. Indeed, the expected number of paths of length~$i$ starting at it is at most~$n^i(c/n)^i$. The same bound for the random tree follows by taking expected sizes of the levels. Markov's inequality now bounds the probability of stopping in either exploration by~$2\sum_{i=0}^R c^i/b$. Letting~$b$ tend to infinity proves both assertions.
\end{proof}

For a finite graph~$G$ write~$U_v(G)$ for~$U_v$ defined in Section~\ref{sec:matching}. We define the limiting variable on finite subtrees of~$T_c$ and pass to the limit in their depths. In particular, we need no probability measure on matchings of an infinite graph.

\begin{lemma}\label{lem:two}
Let~$T_c^{(r)}=\ball r{T_c}o$. Then the limit
\begin{equation*}
 U_\beta(c)=\lim_{r\to\infty}U_o(T_c^{(r)})
\end{equation*}
exists almost surely and belongs to~$(0,2]$. Let~$U_\beta'(c)$ have the same distribution as~$U_\beta(c)$ and be independent of it. With~$U_u,U_v,U_{uv}$ computed in~$J(G_n^-)$, we have
\begin{equation}\label{eq:twolimit}
 (U_u,U_v,U_{uv})\distto
 \bigl(U_\beta(c),U_\beta'(c),U_\beta(c)U_\beta'(c)\bigr)\,.
\end{equation}
\end{lemma}

\begin{proof}
\emph{Controlling the degrees.}
All edge weights of the auxiliary graphs are at most~$W=e^{2\beta M}$. In~$J(G)$, each~$v_i$ has degree~$d_G(v)+1$, and each~$v_e$ has degree three. Map~$v_i$ and~$v_e$ to~$v$. Under this map an edge of~$J(G)$ either has both ends mapped to the same vertex or maps to an edge of~$G$. Thus a walk of length at most~$R$ from~$v_i$ can use only vertices mapped to~$\ball RGv$. All edges incident with these latter vertices in~$G$ are visible in~$\ball{R+1}Gv$. Consequently, $\ball{R+1}Gv$ determines the weighted graph~$\ball R{J(G)}{v_i}$ and the full degrees of its vertices.

For~$R\ge3$, put~$d_R=\lceil CR/\log R\rceil$, where~$C$ is sufficiently large in terms of~$c$. Let~$\mathcal A_R$ be the event that all vertices of~$T_c$ at levels zero to~$R$ have degree at most~$d_R$. The vertices at level~$i$ are determined before their successors are chosen, and their expected number is~$c^i$. A vertex has at most one neighbour in the preceding level. Hence
\begin{equation}\label{eq:degree-event}
 \Prob(\mathcal A_R^c)
 \le (R+1)\max\{1,c\}^R\Prob\bigl(\Poi(c)\ge d_R\bigr)\,.
\end{equation}
For~$c>0$ and an integer~$k>c$, applying Markov's inequality to~$(k/c)^X$ for~$X\sim\Poi(c)$ gives~$\Prob(X\ge k)\le(ec/k)^k$. Since~$d_R\log(d_R/(ec))=(C+o(1))R$, the right-hand side of~\eqref{eq:degree-event} is summable for~$C>\log\max\{1,c\}+1$. For~$c=0$ the tree consists of its root. In either case, the first Borel--Cantelli lemma shows that almost surely~$\mathcal A_R$ holds for all sufficiently large~$R$.

\emph{Taking finite subtrees.}
Put~$D_R=d_R+3$ and let
\begin{equation*}
 \delta_R=\log(1+D_RW)\left(\frac{D_RW}{1+D_RW}\right)^R
 \le\log(1+D_RW)\exp\!\left(-\frac{R}{1+D_RW}\right).
\end{equation*}
With~$W$ fixed, the first factor on the right is~$O(\log R)$ and~$R/(1+D_RW)$ is at least a positive constant times~$\log R$ for all large~$R$. Thus~$\delta_R\to0$. On~$\mathcal A_R$, the auxiliary graphs obtained from~$T_c^{(r)}$ and~$T_c^{(s)}$ with~$r,s\ge R+1$ satisfy the hypotheses of Lemma~\ref{lem:local} at each of~$o_1,o_2$ with~$d=D_R$. The logarithms of the corresponding probabilities therefore differ by at most~$\delta_R$. Almost surely, each sequence of logarithms is Cauchy. Its limit is finite since the degree of the root is finite and~\eqref{eq:recursion-p} gives a positive lower bound independent of~$r$. Adding the two limiting probabilities gives~$U_\beta(c)$. This is a function of the random tree, since only the matching has been averaged out.

\emph{Passing to the two roots of the finite graph.}
For~$w\in\{u,v\}$ let~$U_w^{(R)}=U_w(\ball{R+1}{G_n^-}w)$. When the degrees through distance~$R$ from~$w$ in~$G_n^-$ are at most~$d_R$, the same comparison gives~$|U_w-U_w^{(R)}|\le2\delta_R$. Here we used~$|s-t|\le|\log s-\log t|$ for~$s,t\in(0,1]$. By Lemma~\ref{lem:explore} the probability that either degree bound fails has limit superior at most~$2\Prob(\mathcal A_R^c)$ for fixed~$R$. The truncated pair converges in distribution to the two values computed on independent copies of~$T_c^{(R+1)}$. To pass to the untruncated pair, test against any continuous function on~$[0,2]^2$. Its change on replacing the pair by the truncated pair is bounded by its modulus of continuity at~$2\delta_R$ in the maximum norm, except on the failure event, where it is at most twice its supremum norm. Let~$n$ tend to infinity and then~$R$ tend to infinity. The error tends to zero and the two tree values converge almost surely on two independent trees. This proves the asserted joint limit for~$(U_u,U_v)$.

\emph{The joint matching probability.}
Write~$J=J(G_n^-)$, and let~$x\in\{u_1,u_2\}$ and~$y\in\{v_1,v_2\}$. Conditional on~$x$ being unmatched, the matching has precisely the distribution on~$J-x$. Therefore
\begin{equation*}
 \Prob_J(x\text{ and }y\text{ are unmatched})=p_J(x)p_{J-x}(y)\,.
\end{equation*}
For fixed~$R$, the distance between~$u$ and~$v$ in~$G_n^-$ exceeds~$R+1$ with probability tending to one by Lemma~\ref{lem:explore}. On this event deleting~$x$ leaves $\ball RJy$ unchanged, by the map to~$G_n^-$ used above. If the degree bound at~$v$ also holds, Lemma~\ref{lem:local} gives~$|p_{J-x}(y)-p_J(y)|\le\delta_R$. Summing over the four choices of~$(x,y)$ yields
\begin{equation*}
 \bigl|U_{uv}-U_uU_v\bigr|
 \le\sum_{i,j=1}^2p_J(u_i)\bigl|p_{J-u_i}(v_j)-p_J(v_j)\bigr|
 \le4\delta_R
\end{equation*}
on these events. Taking the two limits in the same order gives~$U_{uv}-U_uU_v\probto0$, which proves~\eqref{eq:twolimit}.
\end{proof}

\subsection{Integrating the expected increment}

Define~$X_\beta(c)=K+\beta^{-1}\log U_\beta(c)$, and define~$X_\beta'(c)$ using the independent copy~$U_\beta'(c)$. For real~$x,y$ put
\begin{equation}\label{eq:h}
 h_\beta(x,y)=\frac{1}{\beta}\log\!\left(1+e^{-2\beta M}
 +e^{\beta(x-M)}+e^{\beta(y-M)}+e^{\beta(x+y)}\right).
\end{equation}
Substituting~$U_\beta(c)=e^{\beta(X_\beta(c)-K)}$ and the corresponding expression for~$U_\beta'(c)$ into~\eqref{eq:delta} explains the choice of~$X_\beta$. Indeed, Lemma~\ref{lem:two} gives convergence in distribution of the increment to~$h_\beta(X_\beta(c),X_\beta'(c))$. By the uniform bound in Lemma~\ref{lem:ratio}, we also have
\begin{equation}\label{eq:increment-limit}
 \lim_{n\to\infty}\E\Delta_{uv}F_{K,\beta}(G_n^-)
 =\E h_\beta\bigl(X_\beta(c),X_\beta'(c)\bigr)\,.
\end{equation}

For~$c\ge0$ set~$f_{n,K,\beta}(c)=n^{-1}\E F_{K,\beta}(\Gbin{c})$. We now relate the expected increment to the change in the limit of these functions. We do so with~$\beta$ fixed.

\begin{lemma}\label{lem:integral}
Fix~$K,M,\beta$ as in Section~\ref{sec:matching}. For every~$c\ge0$, the sequence~$f_{n,K,\beta}(c)$ has a limit~$f_{K,\beta}(c)$. For~$0\le a\le b$,
\begin{equation}\label{eq:integral}
 f_{K,\beta}(b)-f_{K,\beta}(a)
 =\frac12\int_a^b\E h_\beta\bigl(X_\beta(c),X_\beta'(c)\bigr)\,dc\,.
\end{equation}
\end{lemma}

\begin{proof}
First allow every potential edge~$e$ to have its own probability~$p_e$. Conditioning on all other edge indicators, the expectation is affine in~$p_e$, and its derivative is the expected difference between the values with~$e$ present and absent. Setting each~$p_e=c/n$ and applying the chain rule contributes a factor~$1/n$ for each potential edge. The normalisation contributes a second factor~$1/n$. By symmetry all~$\binom n2$ differences have the same expectation, so
\begin{equation*}
 f_{n,K,\beta}'(c)
 =\frac{\binom n2}{n^2}\E\Delta_{uv}F_{K,\beta}(G_n^-)
 =\frac{n-1}{2n}\E\Delta_{uv}F_{K,\beta}(G_n^-)\,.
\end{equation*}
For~$c=0$ the auxiliary graph consists of~$n$ disjoint edges, each of weight~$e^{\beta(2K-1)}$. Consequently~$f_{n,K,\beta}(0)=\beta^{-1}\log(1+e^{-\beta(2K-1)})$, independently of~$n$.

Integrate the derivative from zero to~$b$. By~\eqref{eq:increment-limit} the integrands converge pointwise, and Lemma~\ref{lem:ratio} bounds them by~$(2K+\beta^{-1}\log 10)/2$ for every~$n>b$. The limiting integrand is measurable as a pointwise limit of continuous functions of~$c$. Dominated convergence gives the existence of~$f_{K,\beta}(b)$. Subtracting the identity with upper limit~$a$ proves~\eqref{eq:integral}.
\end{proof}

\begin{proof}[Proof of Proposition~\ref{prop:fixed}]
Since~$\E e(\Gbin{c})=c(n-1)/2$, Lemma~\ref{lem:approx} gives
\begin{equation*}
 0\le f_{n,K,\beta}(c)-\frac{\E F_K(\Gbin{c})}{n}
 \le\frac{\log 2}{\beta}\left(1+\frac{5c}{2}\right).
\end{equation*}
For every fixed~$\beta$, the first term in the difference converges by Lemma~\ref{lem:integral}. The limit superior and the limit inferior of the second term thus lie in the same interval of length at most~$(1+5c/2)(\log 2)/\beta$. They coincide since~$\beta$ can be arbitrarily large. The resulting limit~$\phi_K(c)$ satisfies
\begin{equation}\label{eq:beta-limit}
 0\le f_{K,\beta}(c)-\phi_K(c)\le\frac{\log 2}{\beta}\left(1+\frac{5c}{2}\right).
\end{equation}
For~$n$ sufficiently large, the difference between~$\E F_K(\Gbin{c})$ and~$n\phi_K(c)$ is at most~$\eps n/2$. Apply Lemma~\ref{lem:concentration} with~$B=2K$, justified by~\eqref{eq:one-edge}, and deviation~$\eps n/2$. This proves the probability estimate.
\end{proof}

\section{A recursion on the random tree}\label{sec:tree}

By~\eqref{eq:beta-limit}, the left-hand side of~\eqref{eq:integral} tends to~$\phi_K(b)-\phi_K(a)$ as~$\beta\to\infty$. It remains to obtain upper and lower bounds for the integral which are independent of~$K$. We shall derive a recursion satisfied by every subsequential limit of~$X_\beta(c)$ and prove the required estimates for every solution of that recursion in the relevant interval.

\subsection{The calculation at the root}

Fix~$c$ and write~$U_\beta=U_\beta(c)$ and~$X_\beta=X_\beta(c)$. Denote the number of successors of~$o$ by~$N$. Conditional on~$N=d$, let~$U_1,\ldots,U_d$ be the values of~$U_\beta$ on the subtrees rooted at the successors, with the edges to~$o$ omitted. These subtrees are independent copies of~$T_c$. Thus the~$U_i$ are independent and have the distribution of~$U_\beta$. Recall~$A=1+e^{2\beta M}$ and~$D=e^{\beta(M+K)}$.

\begin{lemma}\label{lem:tree-formula}
Conditional on~$N=d$, put~$z_i=(D+D^2U_i)/(A+DU_i)$ for~$1\le i\le d$. Then almost surely
\begin{equation}\label{eq:tree-formula}
 U_\beta=\frac{2+2\sum_{i=1}^d z_i}
 {1+e^{\beta(2K-1)}+2\sum_{i=1}^d z_i+2\sum_{1\le i<j\le d}z_iz_j}\,.
\end{equation}
\end{lemma}

\begin{proof}
First do the calculation on a finite rooted tree, with~$U_i$ defined on the corresponding finite subtrees. Let~$v$ be the~$i$th successor of~$o$, write~$e=ov$, and denote the weighted sum of matchings for the subtree at~$v$ by~$Z_i$. We distinguish whether~$o_e$ is matched to either~$o_1$ or~$o_2$.

If it is matched to neither, we may leave~$o_e,v_e$ unmatched, use~$o_ev_e$, or match~$v_e$ to an unmatched vertex of~$\{v_1,v_2\}$. Summing over the matchings in the subtree gives the factor~$Z_i(A+DU_i)$. If instead~$o_e$ is matched to a specified one of~$o_1,o_2$, this edge contributes~$D$, the edge~$o_ev_e$ is unavailable, and~$v_e$ can be left unmatched or matched to a vertex of~$\{v_1,v_2\}$. The factor is then~$Z_iD(1+DU_i)$. The ratio of the second factor to the first is~$z_i$.

Divide all weights by~$\prod_i Z_i(A+DU_i)$. When neither~$o_1$ nor~$o_2$ is matched to a vertex~$o_e$, the two possibilities at the root have weights~$1$ and~$e^{\beta(2K-1)}$. Only the first leaves any unmatched vertices at the root, and it leaves two. When exactly one is matched to a vertex~$o_e$ corresponding to successor~$i$, the two choices at the root have total weight~$2z_i$ and each leaves one vertex unmatched. When both are matched in this way, distinct successors~$i,j$ are required, and the two assignments have total weight~$2z_iz_j$. Neither assignment leaves a vertex unmatched. Summing gives the denominator of~\eqref{eq:tree-formula}, and weighting each choice by the number of unmatched vertices at the root gives the numerator.

Apply the finite identity to~$T_c^{(r)}$. Almost surely the root has finitely many successors. By Lemma~\ref{lem:two}, as~$r\to\infty$ the root value and all~$d$ subtree values converge almost surely. The denominators in the formula for~$z_i$ and in~\eqref{eq:tree-formula} are positive and bounded away from zero. Passing to the limit proves the identity.
\end{proof}

\subsection{Letting \texorpdfstring{$\beta$}{beta} tend to infinity}

We use Lemma~\ref{lem:tree-formula} to describe the limiting recursion using independent copies of a real random variable~$X$. Take~$N\sim\Poi(c)$ independently of~$X_1,X_2,\ldots$, where the~$X_i$ are independent with the distribution of~$X$. When~$N\ge1$ let~$a$ and~$b$ be the two largest values among~$X_1,\ldots,X_N$, in non-increasing order and counting repetitions, with~$b=-\infty$ for~$N=1$.

\begin{lemma}\label{lem:limit-recursion}
Fix~$K\ge2$, $M>K+2$ and~$c\ge0$. The laws of~$X_\beta(c)$, $\beta\ge1$, are tight. Every subsequential limit as~$\beta\to\infty$ is supported on~$[-K,K]$ and is the law of a random variable satisfying
\begin{equation}\label{eq:rde}
 X\law
 \begin{cases}
  1-K & \text{if }N=0,\\
  \min\{K,1+a,-b\} & \text{if }N\ge1.
 \end{cases}
\end{equation}
\end{lemma}

\begin{proof}
Conditional on~$N=d$, each of~$o_1,o_2$ is incident with one edge of weight~$e^{\beta(2K-1)}$ and~$d$ of weight~$e^{\beta(M+K)}$ in~$J(T_c^{(r)})$ for every~$r\ge1$. By~\eqref{eq:recursion-p} and the bound~$p_J(x)\le1$,
\begin{equation*}
 U_\beta\ge \frac{2}{1+e^{\beta(2K-1)}+de^{\beta(M+K)}}
 \ge \frac{2e^{-\beta(M+K)}}{d+2}\,.
\end{equation*}
Together with~$U_\beta\le2$, this gives
\begin{equation*}
 -M-\frac{\log(d+2)}{\beta}\le X_\beta\le K+\frac{\log 2}{\beta}\,.
\end{equation*}
The law of~$N$ does not depend on~$\beta$. These bounds prove tightness and show that any limit along~$\beta\to\infty$ is supported on~$[-M,K]$.

Take a sequence~$\beta_m\to\infty$ along which~$X_{\beta_m}\distto X$. For fixed~$d$, the vector of the~$d$ independent subtree values~$K+\beta_m^{-1}\log U_i$ converges in distribution to~$(X_1,\ldots,X_d)$. For a subtree value~$x_i=K+\beta^{-1}\log U_i$ we have the exact identity
\begin{equation}\label{eq:zi}
 \frac{\log z_i}{\beta}
 =K+\frac{1}{\beta}\log\bigl(e^{-\beta M}+e^{\beta x_i}\bigr)
 -\frac{1}{\beta}\log\bigl(1+e^{-2\beta M}+e^{\beta(x_i-M)}\bigr).
\end{equation}
For real numbers~$u_1,\ldots,u_k$, factoring out the largest exponential gives
\begin{equation}\label{eq:max}
 0\le\frac{1}{\beta}\log\sum_{i=1}^k e^{\beta u_i}-\max_{1\le i\le k}u_i
 \le\frac{\log k}{\beta}\,.
\end{equation}
Consequently the right-hand side of~\eqref{eq:zi} differs from~$K+\max\{-M,x_i\}-\max\{0,x_i-M\}$ by at most~$(\log 2+\log 3)/\beta$. This continuous function of~$x_i$ equals~$K+x_i$ on~$[-M,K]$.

Apply~\eqref{eq:max} to the numerator and denominator of~\eqref{eq:tree-formula}, repeating a term twice when it has coefficient two. For fixed~$d$ the numbers of terms are fixed. The errors in replacing the two logarithms divided by~$\beta$ by maxima tend to zero, as do the errors from~\eqref{eq:zi}, since each product uses at most two factors. If~$d\ge2$, the largest single exponent in the limit is~$K+a$, and the largest exponent from a pair of distinct successors is~$2K+a+b$. The continuous mapping theorem now gives, conditional on~$N=d\ge1$, the limiting expression
\begin{equation}\label{eq:unsimplified}
 K+\max\{0,K+a\}-\max\{2K-1,K+a,2K+a+b\}\,,
\end{equation}
where the last term of the second maximum is omitted when~$d=1$. When~$d=0$, formula~\eqref{eq:tree-formula} gives the limit~$K-(2K-1)=1-K$. To remove the conditioning, test against a bounded continuous function. Sum the conditional limits for~$d$ up to a fixed bound and then let this bound tend to infinity. The omitted contribution is bounded by the supremum norm of the function times a Poisson tail. Hence the mixture of the limiting expressions has the law of~$X$.

We still have to restrict the support from~$[-M,K]$ to~$[-K,K]$. If~$a<-K$, then~$K+a<0$ and the pair term, when present, is negative. Expression~\eqref{eq:unsimplified} is then~$1-K$. If~$a\ge-K$, subtracting each of the three possible denominator exponents from~$2K+a$ gives~$1+a$, $K$ and~$-b$, respectively. Their minimum belongs to~$[-K,K]$ since~$a\ge-K$ and~$b\le K$. Thus the mixture is supported on~$[-K,K]$. Its independent copies~$X_i$ are consequently in this interval almost surely, so the case~$a<-K$ has probability zero. This yields~\eqref{eq:rde}.
\end{proof}

\subsection{Bounds independent of the penalty}

The next lemma is the main estimate. The upper bound requires control of the positive tail of~$X$ even when~$K$ is large. The lower bound ensures that the mean increase in~\eqref{eq:integral} stays positive. We use neither uniqueness of a solution of~\eqref{eq:rde} nor any assumption that it is integer-valued.

\begin{lemma}\label{lem:tail}
For every compact interval~$I\subset(1,\infty)$ there are constants~$A_I<\infty$ and~$a_I>0$ with the following property. If~$c\in I$, $K\ge2$ is an integer and the law of~$X$ is supported on~$[-K,K]$ and satisfies~\eqref{eq:rde}, then~$\E X_+\le A_I$ and~$\Prob(X>3/2)\ge a_I$.
\end{lemma}

\begin{proof}
Write~$I=[c_0,c_1]$ and~$\lambda=\log c$. Since a probability distribution has at most countably many atoms, we can choose~$\theta\in(0,1/2)$ such that none of the numbers~$j+\theta$ and~$j-\theta$, $j\in\mathbb Z$, is an atom of~$X$. The choice may depend on the distribution. All bounds below will be independent of this choice. Define~$s_j=c\Prob(X\ge j+\theta)$ for~$j\ge0$ and~$r_j=c\Prob(X\ge-j-\theta)$ for~$j\ge1$. The sequence~$(s_j)$ is non-increasing, the sequence~$(r_j)$ is non-decreasing, and~$s_0\le r_1$.

\emph{Positive thresholds.}
When~$N=1$, the value on the right of~\eqref{eq:rde} is~$\min\{K,1+X_1\}$. Thus for every~$t\le K$,
\begin{equation}\label{eq:single}
 \Prob(X\ge t)\ge ce^{-c}\Prob(X\ge t-1)\,.
\end{equation}
Starting at~$t=K$ and iterating~$2K$ times gives~$\Prob(X=K)\ge(ce^{-c})^{2K}>0$. In particular, $s_1>0$.

For disjoint Borel sets~$B_1,\ldots,B_k$, put~$p_j=\Prob(X\in B_j)$ and let~$N_j$ count the indices~$i\le N$ with~$X_i\in B_j$. The variables~$N_j$ are independent Poisson variables of means~$cp_j$. Indeed, for~$0\le t_j\le1$, conditioning on~$N$ gives
\begin{equation*}
 \E\prod_{j=1}^k t_j^{N_j}
 =\E\left[\left(1+\sum_{j=1}^k p_j(t_j-1)\right)^N\right]
 =\prod_{j=1}^k\exp\bigl(cp_j(t_j-1)\bigr)\,.
\end{equation*}
This is the product of the corresponding Poisson probability generating functions.

Take~$t=j+\theta$ with~$1\le j\le K-1$. The value at~$N=0$ is below~$t$. For~$N\ge1$, the minimum in~\eqref{eq:rde} is at least~$t$ precisely when~$a\ge t-1$ and~$b\le-t$. Since~$t-1>-t$, there must be exactly one value at least~$t-1$ and no further value above~$-t$. The counts in~$[t-1,\infty)$ and~$(-t,t-1)$ have means~$s_{j-1}$ and~$r_j-s_{j-1}$, respectively. The thresholds carry no mass. Hence
\begin{equation*}
 \frac{s_j}{c}=s_{j-1}e^{-s_{j-1}}e^{-(r_j-s_{j-1})}=s_{j-1}e^{-r_j}\,.
\end{equation*}
Equivalently, for~$1\le j\le K-1$,
\begin{equation}\label{eq:positive}
 s_j=s_{j-1}e^{\lambda-r_j}\,.
\end{equation}
As~$0<s_1\le s_0$, we deduce that~$r_1\ge\lambda$.

\emph{Negative thresholds.}
Put~$q(s)=(1+s)e^{-s}$ for~$s\ge0$. This is the probability that a Poisson variable of mean~$s$ is at most one. Let~$t=-j-\theta$ for~$1\le j\le K-2$. Now~$t>1-K$, so the value at~$N=0$ is less than~$t$. We need at most one value above~$-t$ and at least one value at least~$t-1$. Since~$t-1<-t$, the event that no value is at least~$t-1$ is contained in the event that at most one exceeds~$-t$. The two relevant means are~$s_j$ and~$r_{j+1}$. Subtraction therefore gives
\begin{equation}\label{eq:negative}
 \frac{r_j}{c}=q(s_j)-e^{-r_{j+1}}\,.
\end{equation}
At~$j=K-1$ we have~$t<1-K$ and~$t-1<-K$. The value at~$N=0$ now meets the threshold, and whenever~$N\ge1$ the inequality~$a\ge t-1$ is automatic. Only the condition that at most one value exceed~$-t$ remains. Thus
\begin{equation}\label{eq:boundary}
 \frac{r_{K-1}}{c}=q(s_{K-1})\,.
\end{equation}
For~$K=2$, the range in~\eqref{eq:negative} is empty and~\eqref{eq:boundary} applies directly at~$j=1$.

\emph{A quadratic estimate.}
Define~$Q_c(r)=e^{-r}+r/c$. By~\eqref{eq:negative} and~$r_{j+1}\ge r_j$, we have~$q(s_j)\le Q_c(r_j)$ when~$j\le K-2$. The same inequality holds at~$K-1$ by~\eqref{eq:boundary}. Since~$e^{-\lambda}=1/c$, we have~$Q_c(\lambda)=q(\lambda)$ and~$Q_c'(\lambda)=0$. Also~$Q_c''(r)=e^{-r}\le1$ for~$r\ge0$. It follows that
\begin{equation*}
 q(s_j)-q(\lambda)\le Q_c(r_j)-Q_c(\lambda)\le\frac12(r_j-\lambda)^2\,.
\end{equation*}
If~$s_j\le\lambda$, then~$q'(s)=-se^{-s}$ gives the lower bound
\begin{equation*}
 q(s_j)-q(\lambda)=\int_{s_j}^\lambda se^{-s}\,ds
 \ge\frac{\lambda^2-s_j^2}{2c}
 \ge\frac{\lambda}{2c}(\lambda-s_j)\,.
\end{equation*}
Combining these two bounds, and using the non-negativity of the right-hand side when~$s_j>\lambda$, we obtain for~$1\le j\le K-1$
\begin{equation}\label{eq:quadratic}
 (\lambda-s_j)_+\le\frac{c}{\lambda}(r_j-\lambda)^2\,.
\end{equation}
The coefficient is bounded on~$I$ because~$c_0>1$.

\emph{Strict inequality at the first threshold.}
Suppose that~$r_1=\lambda$. By~\eqref{eq:quadratic} and~$s_1\le s_0\le r_1$, we must have~$s_1=s_0=\lambda$. If~$s_j=r_j=\lambda$ for some~$j\le K-2$, then~\eqref{eq:negative} gives~$e^{-r_{j+1}}=q(\lambda)-\lambda/c=1/c$. Hence~$r_{j+1}=\lambda$ and~\eqref{eq:positive} gives~$s_{j+1}=\lambda$. It follows that~$s_{K-1}=r_{K-1}=\lambda$, also when~$K=2$. But~\eqref{eq:boundary} would give~$\lambda=cq(\lambda)=1+\lambda$. This proves~$r_1>\lambda$.

\emph{A uniform lower bound on~$r_1-\lambda$.}
Choose an integer~$J\ge2$ such that~$J\log c_0>1$. We first consider~$K\ge J+1$ and put~$\delta=r_1-\lambda>0$. We show that~$r_J-\lambda$ is at most a constant times~$\delta$. For~$1\le j<J$, equation~\eqref{eq:negative} gives
\begin{equation*}
 e^{-\lambda}-e^{-r_{j+1}}
 =q(\lambda)-q(s_j)+\frac{r_j-\lambda}{c}\,.
\end{equation*}
As~$q$ is decreasing and~$|q'(s)|\le1$ for~$s\ge0$, the first difference on the right is at most~$(s_j-\lambda)_+\le\delta$, where we used~$s_j\le s_0\le r_1$. On the other hand, $\lambda\le r_{j+1}\le c_1$, so the left-hand side is at least~$e^{-c_1}(r_{j+1}-\lambda)$. We conclude that
\begin{equation*}
 0\le r_{j+1}-\lambda\le e^{c_1}\bigl(\delta+r_j-\lambda\bigr)\,.
\end{equation*}
Starting with~$r_1-\lambda=\delta$ and iterating at most~$J-1$ times gives~$r_J-\lambda\le B_I\delta$ for a constant~$B_I$ depending only on~$I$. Applying~\eqref{eq:quadratic} at~$j=J$ yields
\begin{equation}\label{eq:upper-loss}
 \lambda-s_J\le\frac{c_1B_I^2}{\log c_0}\delta^2\,.
\end{equation}

In the other direction, each factor in~\eqref{eq:positive} is at most~$e^{-\delta}$ because~$r_j\ge r_1$. Hence~$s_J\le(\lambda+\delta)e^{-J\delta}$. Using~$e^{J\delta}\ge1+J\delta$ and~$\delta\le c_1$, we find
\begin{equation}\label{eq:lower-loss}
 \lambda-s_J\ge\lambda-\frac{\lambda+\delta}{1+J\delta}
 =\frac{(J\lambda-1)\delta}{1+J\delta}
 \ge\frac{J\log c_0-1}{1+Jc_1}\delta\,.
\end{equation}
The last coefficient is positive. Comparing~\eqref{eq:upper-loss} and~\eqref{eq:lower-loss} and dividing by~$\delta>0$ gives a constant~$\kappa_I>0$ such that~$r_1-\lambda\ge\kappa_I$ for all~$K\ge J+1$ and all~$c\in I$.

\emph{The two probability bounds.}
For~$K\ge J+1$, iteration of~\eqref{eq:positive} now gives~$s_j/c\le e^{-\kappa_I j}$ for~$0\le j\le K-1$. For~$j\ge K$ we have~$s_j=0$. Integrate the tail of~$X_+$ over~$[0,\theta]$ and then over the intervals~$[j+\theta,j+1+\theta]$ to obtain
\begin{equation*}
 \E X_+\le\theta+\sum_{j=0}^{\infty}\frac{s_j}{c}
 \le\frac12+\frac{1}{1-e^{-\kappa_I}}\,.
\end{equation*}
For~$2\le K\le J$ the bound~$X_+\le J$ suffices. This proves the first assertion with a constant depending only on~$I$.

For every~$K\ge2$, the inequality~$r_1\ge\lambda$ gives~$\Prob(X\ge-1-\theta)\ge(\log c)/c$. Apply~\eqref{eq:single} three times, starting at~$t=2-\theta\le K$. Since~$2-\theta>3/2$, this gives
\begin{equation*}
 \Prob(X>3/2)\ge\Prob(X\ge2-\theta)\ge(ce^{-c})^3\frac{\log c}{c}\,.
\end{equation*}
The last expression is continuous and positive on~$I$. Its minimum is a permissible~$a_I$.
\end{proof}

\subsection{The change in the limit as \texorpdfstring{$c$}{c} increases}

We can now bound the integral in~\eqref{eq:integral}. The bounds of Lemma~\ref{lem:tail} hold for all possible limiting laws, so we may choose subsequences separately for each~$c$.

\begin{proof}[Proof of Proposition~\ref{prop:regular}]
Fix~$K$ and a compact interval~$I\subset(1,\infty)$. For~$c\in I$ write~$H_\beta(c)=\E h_\beta(X_\beta(c),X_\beta'(c))$. The bound of Lemma~\ref{lem:ratio} and~\eqref{eq:increment-limit} give~$0\le H_\beta(c)\le 2K+\log 10$.

For a fixed~$c\in I$, take any sequence of~$\beta$ tending to infinity. By Lemma~\ref{lem:limit-recursion}, some subsequence satisfies~$X_\beta(c)\distto X$, where~$X$ satisfies~\eqref{eq:rde} and is supported on~$[-K,K]$. Along this subsequence the pair converges in distribution to independent copies~$X,X'$. By~\eqref{eq:max}, the function~$h_\beta(x,y)$ differs from~$\max\{0,-2M,x-M,y-M,x+y\}$ by at most~$(\log 5)/\beta$. On~$[-K,K]^2$ this maximum is~$(x+y)_+$ since~$M>K$. We deduce that
\begin{equation*}
 h_\beta(X_\beta(c),X_\beta'(c))\distto (X+X')_+\,.
\end{equation*}
The random variables on the left are bounded by~$2K+\log 10$, as follows from~\eqref{eq:h} and~$U_\beta,U_\beta'\le2$. Their expectations therefore converge to~$\E(X+X')_+$.

By independence and Lemma~\ref{lem:tail}, the event~$\{X>3/2,\ X'>3/2\}$ has probability at least~$a_I^2$. On this event the sum exceeds three. For the upper bound we use~$(X+X')_+\le X_++X'_+$. We obtain
\begin{equation*}
 3a_I^2\le\E(X+X')_+\le 2A_I\,.
\end{equation*}
Every sequence of~$\beta$ tending to infinity has a subsequence giving these bounds. Thus at each~$c\in I$,
\begin{equation*}
 3a_I^2\le\liminf_{\beta\to\infty}H_\beta(c)
 \le\limsup_{\beta\to\infty}H_\beta(c)\le2A_I\,.
\end{equation*}

Let~$a\le b$ be in~$I$. Apply Fatou's lemma along the positive integers~$\beta$ to~$H_\beta$ and to~$2K+\log 10-H_\beta$ on~$[a,b]$. Both are non-negative measurable functions. By~\eqref{eq:integral} and~\eqref{eq:beta-limit} we obtain the desired inequalities with constants depending only on~$I$,
\begin{equation*}
 \frac{3a_I^2}{2}(b-a)\le\phi_K(b)-\phi_K(a)\le A_I(b-a)\,.\qedhere
\end{equation*}
\end{proof}

We first let~$n\to\infty$ with~$K$ and~$\beta$ fixed in Lemma~\ref{lem:integral}. We then let~$\beta\to\infty$ for fixed~$K$ in the preceding proof. Only now do we take the limit in~\eqref{eq:phi}. In particular, no assertion about convergence of the derivatives of~$\phi_K$ is needed.

\section{Joining paths into a cycle}\label{sec:joining}

For~$1<c'<c$ we first choose disjoint paths in~$\Gbin{c'}$ covering at least~$(\phi(c')-\eps)n$ vertices for an arbitrarily small fixed~$\eps>0$. We then add an independent random graph to obtain~$\Gbin{c}$. To use these extra edges efficiently, we allow a path to be entered near its first vertex and left near its last vertex. This gives many possible edges between any two paths at the cost of a small proportion of their vertices.

\subsection{Two elementary estimates}

We use the following consequence of depth-first search. For applications of the same search to long paths in random graphs, see Krivelevich and Sudakov~\cite{KS}. Our digraphs have no loops and at most one edge in each direction between distinct vertices. Paths and cycles in a digraph follow the directions of their edges.

\begin{lemma}\label{lem:dfs}
Let~$D$ be a digraph of order~$N$ and let~$r$ be an integer with~$1\le r<N/4$. Suppose that for every ordered pair~$(A,B)$ of disjoint sets of~$r$ vertices there is an edge directed from~$A$ to~$B$. Then~$D$ has a directed cycle of length at least~$N-4r$.
\end{lemma}

\begin{proof}
Maintain a set~$S$ of vertices whose search is complete, a set~$T$ of unvisited vertices and an ordered list of the remaining vertices. Initially~$S$ and the list are empty and~$T=V(D)$. If the list is empty and~$T$ is non-empty, move any vertex of~$T$ to the list. If the list ends in~$x$ and there is an edge from~$x$ to some~$y\in T$, remove~$y$ from~$T$ and append it to the list. If no such edge exists, remove~$x$ from the list and put it in~$S$.

The list always forms a directed path when non-empty. Also, there is never an edge directed from~$S$ to~$T$, since a vertex is put in~$S$ only after it has no edge to~$T$, and~$T$ can only shrink. Each vertex enters the list once and subsequently enters~$S$ once. At the first time~$|S|=r$, we must have~$|T|<r$, since otherwise~$S$ and any~$r$ vertices of~$T$ would violate the hypothesis. The list at that time is a directed path~$x_1\ldots x_m$ with~$m\ge N-2r+1$.

The first and last~$r$ vertices of this path are disjoint because~$N>4r$. There is an edge from some~$x_j$ with~$j\ge m-r+1$ to some~$x_i$ with~$i\le r$. Together with the subpath from~$x_i$ to~$x_j$, it gives a directed cycle of length at least~$m-2r+2\ge N-4r+3$.
\end{proof}

For the almost sure assertion we need a summable bound on the probability of losing many vertices when short cycles are discarded. Only disjoint cycles need to be counted.

\begin{lemma}\label{lem:short}
Fix~$c'\ge0$, an integer~$T\ge3$ and~$\tau>0$. Let~$\mathcal B_n$ be the event that~$\Gbin{c'}$ contains a family of disjoint cycles, each of length at most~$T$, whose union has at least~$\tau n$ vertices. Put~$k=\lceil\tau n/T\rceil$ and~$C_T=\sum_{j=3}^T(c')^j/(2j)$. Then~$\Prob(\mathcal B_n)\le C_T^k/k!$, and these probabilities are summable in~$n$.
\end{lemma}

\begin{proof}
On~$\mathcal B_n$ there are at least~$k$ such cycles. For prescribed lengths~$j_1,\ldots,j_k$ in~$\{3,\ldots,T\}$, let~$s=j_1+\cdots+j_k$. If~$s>n$, there is no such ordered family. Otherwise the number of ordered families of disjoint cycles of these lengths on~$[n]$ is~$(n)_s/\prod_{i=1}^k(2j_i)$. Indeed, list their vertices in order and divide by the choices of a starting vertex and a direction on each cycle. Each family requires exactly~$s$ distinct edges and occurs with probability~$(c'/n)^s$. The expected number of ordered families with these lengths is therefore at most~$\prod_{i=1}^k\bigl((c')^{j_i}/(2j_i)\bigr)$. Summing over lengths gives at most~$C_T^k$ ordered families in expectation. Each unordered family is counted~$k!$ times. Markov's inequality gives the probability bound. Since~$k$ grows linearly with~$n$ and each value of~$k$ occurs for a bounded number of~$n$, summability follows from~$\sum_{k\ge0} C_T^k/k!=e^{C_T}$.
\end{proof}

\subsection{The lower bound}

We quantify the loss from joining the paths. We keep~$c'<c$ fixed throughout the construction. The lower bound will hold for every such~$c'$, allowing us to use continuity at~$c$ afterwards.

\begin{lemma}\label{lem:join}
For every~$1<c'<c$ and every~$\eps>0$,
\begin{equation*}
 \sum_n\Prob\bigl(L(\Gbin{c})<(\phi(c')-\eps)n\bigr)<\infty\,.
\end{equation*}
\end{lemma}

\begin{proof}
Write~$\eta=\phi(c')>0$. We may assume that~$\eps<\eta$. Choose~$\tau>0$ so small that~$\tau<1/16$, $3\tau<\eta$ and
\begin{equation}\label{eq:tau}
 (1-4\tau)(1-2\tau)(\eta-3\tau)>\eta-\eps\,.
\end{equation}
This is possible since the product tends to~$\eta$ as~$\tau\downarrow0$. Choose an integer~$\ell\ge2/\tau$ large enough that
\begin{equation}\label{eq:ell}
 \frac{(c-c')\tau^4\ell(\eta-3\tau)}{8}>\log 4+1\,.
\end{equation}
After fixing~$\ell$, choose integers~$K\ge2$ and~$T\ge3$ such that~$\ell/(2K+1)+\ell/T<\tau$. These choices are independent of~$n$.

\emph{Choosing the paths.}
First reveal~$G'=\Gbin{c'}$ and choose a spanning subgraph~$H$ attaining~$F_K(G')$ in which every non-trivial path component has order at least~$2K+1$. All choices at this stage, including the choice of~$H$ in case of a tie, are made by fixed rules using just~$G'$ and the vertex labels. By Proposition~\ref{prop:fixed} and~$\phi_K(c')\ge\eta$, the inequality~$F_K(G')\ge(\eta-\tau)n$ fails with probability summable in~$n$. Since~$F_K(G')$ deducts a non-negative penalty from the number of non-isolated vertices of~$H$, the latter number is at least~$(\eta-\tau)n$ whenever this inequality holds.

Ignore the isolated vertices and discard every cycle component of length at most~$T$. By Lemma~\ref{lem:short}, outside an event of summable probability this discards fewer than~$\tau n$ vertices. Delete one edge of each remaining cycle, retaining all its vertices. The original non-trivial paths number at most~$n/(2K+1)$ and the paths obtained from cycles number at most~$n/T$, since these components were disjoint. Divide each path, in order, into disjoint subpaths of order~$\ell$ and discard the remaining fewer than~$\ell$ vertices at one end. By the choice of~$K,T$, this last operation discards at most
\begin{equation*}
 \ell\left(\frac{n}{2K+1}+\frac{n}{T}\right)<\tau n
\end{equation*}
vertices. Write~$Q_1,\ldots,Q_N$ for the resulting paths. Except on an event whose probability is summable in~$n$, we have
\begin{equation}\label{eq:N}
 (\eta-3\tau)n\le N\ell\le n\,.
\end{equation}

\emph{The independent edges.}
Choose a direction along each~$Q_i$ before revealing further edges. Let~$A_i$ consist of its first~$t=\lfloor\tau\ell\rfloor$ vertices and~$B_i$ of its last~$t$ vertices. Since~$\ell\ge2/\tau$, we have~$t\ge\tau\ell/2$. All~$2N$ sets are pairwise disjoint, including~$A_i$ and~$B_i$ on the same path.

Independently of~$G'$, take a graph~$G''$ on~$[n]$ in which every edge occurs independently with probability~$p''=(c-c')/(n-c')$. The probability that a given edge is absent from~$G'\cup G''$ is~$(1-c'/n)(1-p'')=1-c/n$. As the two indicators for each edge are independent of the indicators for all other edges, the union has the distribution of~$\Gbin{c}$.

Form a digraph on~$[N]$. For~$i\ne j$ put in an edge directed from~$i$ to~$j$ if~$G''$ has an edge between~$B_i$ and~$A_j$. Conditional on~$G'$, this event depends only on the~$t^2$ unordered pairs with one end in~$B_i$ and the other in~$A_j$. Any such pair determines~$i$ and~$j$ uniquely, since exactly one end belongs to a set~$B_i$ and the other to a set~$A_j$. In particular, the reverse direction uses the distinct pairs between~$B_j$ and~$A_i$. All the directed edge indicators are consequently independent, with common probability~$p_*=1-(1-p'')^{t^2}$.

Since~$t$ is fixed and~$p''\to0$, we have~$t^2p''\le1$ for all sufficiently large~$n$. The inequalities~$1-x\le e^{-x}$ and~$1-e^{-x}\ge x/2$ for~$0\le x\le1$ give
\begin{equation*}
 p_*\ge 1-e^{-t^2p''}\ge\frac{t^2p''}{2}
 \ge\frac{(c-c')\tau^2\ell^2}{8n}\,.
\end{equation*}
On~\eqref{eq:N} this implies~$p_*N\ge(c-c')\tau^2\ell(\eta-3\tau)/8$.

\emph{Finding and using a directed cycle.}
Set~$r=\lceil\tau N\rceil$. On~\eqref{eq:N} we have~$N\ge(\eta-3\tau)n/\ell$, so~$r<N/4$ for large~$n$. For any ordered pair of disjoint~$r$-sets, the conditional probability that no edge goes from the first to the second is~$(1-p_*)^{r^2}$. There are at most~$4^N$ ordered pairs of subsets of~$[N]$. By the union bound, the conditional probability that some pair violates the hypothesis of Lemma~\ref{lem:dfs} is at most
\begin{equation*}
 4^N e^{-p_*r^2}\le
 \exp\bigl(N(\log 4-\tau^2p_*N)\bigr)\le e^{-N}\,,
\end{equation*}
where the last inequality follows from~\eqref{eq:ell}. On~\eqref{eq:N} this is at most~$\exp(-(\eta-3\tau)n/\ell)$, a summable bound independent of the realisation of~$G'$. Hence the unconditional probability of failure, including the failure of~\eqref{eq:N}, is summable.

On success, Lemma~\ref{lem:dfs} gives a directed cycle through at least~$N-4r$ vertices. For each directed edge from~$i$ to~$j$ on this cycle, choose one edge of~$G''$ from~$B_i$ to~$A_j$. On each visited path~$Q_i$, the edge coming from the preceding path ends at a vertex of~$A_i$, and the edge going to the next path starts at a vertex of~$B_i$. The first vertex precedes the second along~$Q_i$. At most~$t-1$ vertices precede the first and at most~$t-1$ follow the second, so the subpath between them contains at least~$\ell-2t$ vertices. These subpaths are disjoint. Each is used once in the cyclic order, so the subpaths together with the chosen edges form a single cycle in~$G'\cup G''$. Its length is at least
\begin{equation*}
 (N-4r)(\ell-2t)
 \ge \left(1-4\tau-\frac4N\right)(1-2\tau)(\eta-3\tau)n\,.
\end{equation*}
By~\eqref{eq:tau} and the lower bound on~$N$ in~\eqref{eq:N}, this is greater than~$(\eta-\eps)n$ for all sufficiently large~$n$. The summable failure bound proves the lemma.
\end{proof}

\subsection{The common limit for \texorpdfstring{$c>1$}{c greater than one}}

The use of a smaller value~$c'$ in Lemma~\ref{lem:join} is the reason for proving continuity of~$\phi$ before identifying it with the limit of the normalised circumference.

\begin{proposition}\label{prop:supercritical}
For each fixed~$c>1$ and each~$\eps>0$, the probabilities of the events
\begin{equation}\label{eq:deviation}
 \bigl\{L(\Gbin{c})<(\phi(c)-\eps)n\bigr\}
 \,\cup\,
 \bigl\{P(\Gbin{c})>(\phi(c)+\eps)n\bigr\}
\end{equation}
are summable in~$n$.
\end{proposition}

\begin{proof}
By~\eqref{eq:phi}, choose a fixed~$K$ with~$\phi_K(c)<\phi(c)+\eps/3$. For all sufficiently large~$n$, we have~$2K<\eps n/3$. By~\eqref{eq:comparison}, the upper deviation of~$P(\Gbin{c})$ in~\eqref{eq:deviation} implies~$F_K(\Gbin{c})>n(\phi_K(c)+\eps/3)$. Proposition~\ref{prop:fixed} gives a summable bound for its probability.

For the lower deviation, Proposition~\ref{prop:regular} and~\eqref{eq:phi} give continuity of~$\phi$ at~$c$. Choose~$1<c'<c$ with~$\phi(c')>\phi(c)-\eps/2$. The lower deviation in~\eqref{eq:deviation} implies~$L(\Gbin{c})<(\phi(c')-\eps/2)n$. Lemma~\ref{lem:join} gives the required summability.
\end{proof}

Since~$L\le P$, the complement of~\eqref{eq:deviation} bounds both normalised quantities within~$\eps$ of~$\phi(c)$. In particular, both converge in probability to~$\phi(c)$ for~$c>1$.

\section{Proof of Theorem~\ref{thm:main}}\label{sec:finish}

It remains to determine~$\phi$ on~$[0,1]$, to check its behaviour at~$1$ and at infinity, and to transfer the result to graphs with a prescribed number of edges.

\begin{proof}[Proof of Theorem~\ref{thm:main}]
\emph{The range~$0\le c\le1$.}
Fix~$0<\eps<1$ and let~$r=\lceil\eps n\rceil$. If~$P(\Gbin{c})\ge r$, then some ordered list of~$r$ distinct vertices has all consecutive pairs adjacent. For large~$n$, the expected number of these lists is
\begin{equation*}
 (n)_r(c/n)^{r-1}
 \le n\prod_{i=0}^{r-1}\left(1-\frac{i}{n}\right)
 \le n\exp\!\left(-\frac{r(r-1)}{2n}\right),
\end{equation*}
where we used~$1-x\le e^{-x}$ in the last step. Since~$r\ge\eps n$, this bound is summable. Thus~$P(\Gbin{c})/n$ and~$L(\Gbin{c})/n$ converge to zero in probability with summable probabilities of every fixed positive deviation. We next check that the function defined by~\eqref{eq:phi} has this same value on~$[0,1]$.

\emph{Continuity at one.}
For fixed~$c>1$ and a positive integer~$j$, let~$V_{\ge j}$ be the set of vertices of~$\Gbin{c}$ belonging to components of order at least~$j$. Whether a vertex lies in~$V_{\ge j}$ is determined by its ball of radius~$j-1$. Indeed, if its component has a vertex at distance at least~$j-1$, a shortest path to that vertex already gives~$j$ vertices in the ball. Otherwise the ball contains the whole component. By symmetry and Lemma~\ref{lem:explore},
\begin{equation*}
 \lim_{n\to\infty}\frac{\E|V_{\ge j}|}{n}
 =\lim_{n\to\infty}\Prob(1\in V_{\ge j})
 =\Prob\bigl(|V(T_c)|\ge j\bigr)\,.
\end{equation*}
Every cycle of length at least~$j$ lies in~$V_{\ge j}$, so~$L(\Gbin{c})\le |V_{\ge j}|+j$. Proposition~\ref{prop:supercritical} gives convergence in probability of~$L(\Gbin{c})/n$ to~$\phi(c)$. Since the ratio belongs to~$[0,1]$, its expectation converges to the same limit. Divide the last inequality by~$n$, take expectations, and let~$n\to\infty$ with~$j$ fixed. Then let~$j\to\infty$. The events on the tree decrease to the event that the tree is infinite, whence
\begin{equation}\label{eq:survival}
 0\le\phi(c)\le\rho(c):=\Prob\bigl(|V(T_c)|=\infty\bigr)\,.
\end{equation}

If the root has~$d$ successors, the tree is finite precisely when all~$d$ independent subtrees are finite. Averaging over~$d$ gives
\begin{equation*}
 1-\rho(c)=\sum_{d=0}^\infty e^{-c}\frac{c^d}{d!}(1-\rho(c))^d=e^{-c\rho(c)}\,.
\end{equation*}
In particular, $\rho(c)\le1-e^{-c}<1$ since the root has no successors with probability~$e^{-c}$. Every subsequential limit~$x$ of~$\rho(c)$ as~$c\downarrow1$ belongs to~$[0,1]$ and satisfies~$1-x=e^{-x}$. For~$x>0$, strict convexity gives~$e^{-x}>1-x$. It follows that~$\rho(c)\to0$ as~$c\downarrow1$. By~\eqref{eq:survival}, $\phi(c)\to0$ as well. The function in~\eqref{eq:phi} is non-negative and non-decreasing on~$[0,\infty)$, so it vanishes throughout~$[0,1]$ and is continuous at~$1$. This also proves that~$\phi(c)<1$ for every finite~$c$.

\emph{Large~$c$.}
Fix~$0<\tau<1/4$ and let~$r=\lceil\tau n\rceil$. The probability that some two disjoint~$r$-sets in~$\Gbin{c}$ have no edge between them is at most
\begin{equation*}
 4^n(1-c/n)^{r^2}\le\exp\bigl(n(\log 4-c\tau^2)\bigr)\,.
\end{equation*}
For every fixed~$c$ with~$c\tau^2>\log 4$ this tends to zero. Replace each edge by two edges with opposite directions. On the complementary event the resulting digraph satisfies Lemma~\ref{lem:dfs} for all sufficiently large~$n$, and the directed cycle obtained there has length at least~$n-4r$. This length tends to infinity, so the cycle also gives a cycle of the same length in the undirected graph. The convergence in Proposition~\ref{prop:supercritical} implies~$\phi(c)\ge1-4\tau$ for every such~$c$. Letting~$\tau\downarrow0$ proves~$\lim_{c\to\infty}\phi(c)=1$.

\emph{A prescribed number of edges.}
Let~$c>0$ and fix~$\eps>0$. By continuity choose~$0<\alpha<c$ such that~$\phi(c-\alpha)>\phi(c)-\eps/2$ and~$\phi(c+\alpha)<\phi(c)+\eps/2$. Put~$m=\lfloor cn/2\rfloor$. Give all~$\binom n2$ possible edges independent uniform labels in~$[0,1]$. Let~$G^-$ and~$G^+$ consist of the edges with labels at most~$(c-\alpha)/n$ and~$(c+\alpha)/n$, respectively. Taking the~$m$ edges of smallest label gives a graph~$G^0$ with the distribution of~$\Gun{c}$, because almost surely the labels are distinct and their order is uniform.

The numbers of edges of~$G^-$ and~$G^+$ have binomial distributions with means~$(c-\alpha)(n-1)/2$ and~$(c+\alpha)(n-1)/2$, respectively. For all sufficiently large~$n$, the first mean is less than~$m-\alpha n/4$ and the second is greater than~$m+\alpha n/4$. Lemma~\ref{lem:concentration} with~$B=1$, applied at~$c-\alpha$ and~$c+\alpha$, shows that the probability of~$e(G^-)>m$ or~$e(G^+)<m$ is summable. Outside this event the common ordering gives~$G^-\subseteq G^0\subseteq G^+$. Both~$L$ and~$P$ are non-decreasing under edge addition. Thus
\begin{equation*}
 L(G^-)\le L(G^0)\le P(G^0)\le P(G^+)\,.
\end{equation*}
The binomial estimates already proved, with error~$\eps/2$ at the two fixed parameters~$c-\alpha$ and~$c+\alpha$, show that the first term is at least~$(\phi(c)-\eps)n$ and the last at most~$(\phi(c)+\eps)n$ except with summable probability. This applies also when~$c-\alpha\le1$. For~$c=0$ both models give the edgeless graph, for which~$L=0$ and~$P=1$.

\emph{Almost sure convergence.}
Fix~$c\ge0$ and take either sequence of graphs in the theorem on any common probability space. For every integer~$k\ge1$, the probabilities that one of the two normalised quantities differs from~$\phi(c)$ by more than~$1/k$ are summable. These probabilities depend only on the individual graph distributions. The first Borel--Cantelli lemma therefore applies without any independence assumption across~$n$. Intersecting the resulting events of probability one over all~$k$ gives both almost sure convergences. Finally, the two-sided inequality for~$\phi$ follows from Proposition~\ref{prop:regular} and~\eqref{eq:phi}. This completes the proof.
\end{proof}

\paragraph{AI Declaration.}
The main result and an initial proof of Theorem~\ref{thm:main} were obtained through discussions with ChatGPT. The complete formalization has been successfully checked with Lean~4, contains no \texttt{sorry}, and relies only on the standard axioms of Lean. It is available at \url{https://github.com/cipriani0322-debug/erdos-longest-cycles-lean}.


\begin{thebibliography}{99}

\bibitem{AKS}
M.~Ajtai, J.~Koml\'os and E.~Szemer\'edi,
The longest path in a random graph,
\emph{Combinatorica} \textbf{1} (1981), 1--12.

\bibitem{Anastos}
M.~Anastos,
A note on long cycles in sparse random graphs,
\emph{Electron. J. Combin.} \textbf{30} (2023), no.~2, Paper No.~P2.21.

\bibitem{AnastosLower}
M.~Anastos,
An improved lower bound on the length of the longest cycle in random graphs,
preprint (2022), \href{https://arxiv.org/abs/2208.06851}{arXiv:2208.06851}.

\bibitem{AEKP}
M.~Anastos, J.~Erde, M.~Kang and V.~Pfenninger,
The law of the circumference of sparse binomial random graphs,
preprint (2025), \href{https://arxiv.org/abs/2503.14336}{arXiv:2503.14336}.

\bibitem{AF}
M.~Anastos and A.~Frieze,
A scaling limit for the length of the longest cycle in a sparse random graph,
\emph{J. Combin. Theory Ser. B} \textbf{148} (2021), 184--208.

\bibitem{BLS}
C.~Bordenave, M.~Lelarge and J.~Salez,
Matchings on infinite graphs,
\emph{Probab. Theory Related Fields} \textbf{157} (2013), 183--208.

\bibitem{Diestel}
R.~Diestel,
\emph{Graph Theory}, 5th ed.,
Graduate Texts in Mathematics, vol.~173, Springer, Berlin, 2017.

\bibitem{DLP}
J.~Ding, E.~Lubetzky and Y.~Peres,
Anatomy of the giant component: The strictly supercritical regime,
\emph{European J. Combin.} \textbf{35} (2014), 155--168.

\bibitem{Erdos}
P.~Erd\H{o}s,
\href{https://users.renyi.hu/~p_erdos/1975-33.pdf}{Problems and results on finite and infinite graphs},
in \emph{Recent Advances in Graph Theory} (Proc. Second Czechoslovak Sympos., Prague, 1974),
Academia, Prague, 1975, pp.~183--192.

\bibitem{ER1959}
P.~Erd\H{o}s and A.~R\'enyi,
On random graphs. I,
\emph{Publ. Math. Debrecen} \textbf{6} (1959), 290--297.

\bibitem{ER1960}
P.~Erd\H{o}s and A.~R\'enyi,
On the evolution of random graphs,
\emph{Publ. Math. Inst. Hungar. Acad. Sci.} \textbf{5} (1960), 17--61.

\bibitem{Frieze}
A.~M.~Frieze,
On large matchings and cycles in sparse random graphs,
\emph{Discrete Math.} \textbf{59} (1986), 243--256.

\bibitem{Gilbert}
E.~N.~Gilbert,
Random graphs,
\emph{Ann. Math. Statist.} \textbf{30} (1959), 1141--1144.

\bibitem{KW}
G.~Kemkes and N.~Wormald,
An improved upper bound on the length of the longest cycle of a supercritical random graph,
\emph{SIAM J. Discrete Math.} \textbf{27} (2013), 342--362.

\bibitem{KomlosSzemeredi}
J.~Koml\'os and E.~Szemer\'edi,
Limit distribution for the existence of Hamiltonian cycles in a random graph,
\emph{Discrete Math.} \textbf{43} (1983), 55--63.

\bibitem{KS}
M.~Krivelevich and B.~Sudakov,
The phase transition in random graphs: A simple proof,
\emph{Random Structures Algorithms} \textbf{43} (2013), 131--138.

\bibitem{Luczak}
T.~\L uczak,
Cycles in a random graph near the critical point,
\emph{Random Structures Algorithms} \textbf{2} (1991), 421--439.

\bibitem{Salez}
J.~Salez,
Weighted enumeration of spanning subgraphs in locally tree-like graphs,
\emph{Random Structures Algorithms} \textbf{43} (2013), 377--397.

\end{thebibliography}
\end{document}